\documentclass[11pt]{amsart}
\usepackage{amssymb}
\usepackage{amsthm}
\usepackage{amsmath}
\usepackage{amsmath,amssymb,mathrsfs}
\usepackage{xcolor}
\usepackage[T1]{fontenc}
\usepackage[utf8]{inputenc}
\usepackage{enumitem}

\def\e{\varepsilon}

\newtheorem{thm}{Theorem}[section]
\newtheorem{lemma}[thm]{Lemma}

\newtheorem{theorem}[thm]{Theorem}

\theoremstyle{definition}

\theoremstyle{remark}

\theoremstyle{definition}

\theoremstyle{remark}

\title[Nonlinear Maps Preserving $q$-Numerical ranges]{Nonlinear Maps Preserving $q$-Numerical ranges of operator products}

\author{Arup Majumdar}
\address{Institute of Mathematics, Czech Academy of Sciences,
\v{Z}itn\'a 25, 115~67 Prague 1, Czech Republic}
\email{arupmajumdar93@gmail.com}

\begin{document}
\begin{abstract}
  In this paper, we characterize surjective maps on the algebra $\mathscr{B}(H)$ of bounded linear operators on a Hilbert space $H$ that preserve the $q$-numerical ranges of products and Jordan products of operators, where $0<q<1$. Motivated by the results of Hou and Di \cite{hou2006maps} concerning preservers of the classical numerical range, we investigate whether the corresponding characterizations remain valid in the setting of $q$-numerical ranges. We establish that the same necessary and sufficient conditions hold for these preservers throughout the range $0<q<1$. Our results thus extend the numerical-range-preserver results of Hou and Di to the broader setting of $q$-numerical ranges.
\end{abstract}

 \maketitle



    \section{Introduction}

In \cite{hou2006maps}, Hou and Di characterized all surjective maps \(\Phi:\mathscr{B}(H)\to\mathscr{B}(H)\) satisfying
\[
W(\Phi(A)\Phi(B))=W(AB),\qquad A,B\in\mathscr{B}(H).
\]
They also investigated related preserver problems involving the identities $W(\Phi(B)\Phi(A)\Phi(B))=W(BAB),$
$W(\Phi(A^*)\Phi(B))=W(A^*B),$
and
$$W(\Phi(B)\Phi(A)^*\Phi(B))=W(BA^*B),$$
for all \(A,B\in\mathscr{B}(H)\).
Motivated by these results, it is natural to ask whether analogous characterizations hold when the numerical range \(W(\cdot)\) is replaced by the \(q\)-numerical range \(W_q(\cdot)\). In this paper, we address these preserver problems and establish corresponding characterizations of surjective maps on \(\mathscr{B}(H)\) satisfying the above identities in terms of \(q\)-numerical ranges. Since \(W_1(A)=W(A)\) for every \(A\in\mathscr{B}(H)\), the case \(q=1\) reduces to the classical numerical-range preserver results. Therefore, our main focus is on the case \(0<q<1\).\\
Recently, in \cite{aouichaoui2026maps}, the authors investigated additive surjective maps \(\Phi:\mathscr{B}(H)\to\mathscr{B}(H)\) satisfying
\[
W_q(\Phi(A)\Phi(B))=W_q(AB),
\qquad A,B\in\mathscr{B}(H),
\]
and established a characterization analogous to that obtained for surjective maps preserving the ordinary numerical range, under the assumptions that \(\dim H\geq 2\) and \(0<q<1\). This result naturally motivates a further investigation of whether the preserver characterizations established in \cite{hou2006maps} can be extended to the setting of \(q\)-numerical ranges without imposing additivity on the surjective map \(\Phi\). In particular, we aim to determine whether the additivity assumption can be removed while retaining analogous structural characterizations for the corresponding \(q\)-numerical-range preserver problems.

\section{Basic Notations}
Throughout this article, \(H\) denotes a finite- or infinite-dimensional complex Hilbert space unless otherwise specified, and $\mathscr{B}(H)$ denotes the algebra of all bounded linear operators on \(H\). The range and null space of $T$ are denoted by $R(T)$ and $N(T)$ respectively. For any subset $W\subseteq\mathbb{C}$, we denote its complex
conjugate by $\overline{W}.$ \(A^*\) denotes the adjoint of an operator \(A\in\mathscr{B}(H)\). For any \(x,y\in H\), the rank-one operator \(x\otimes y\) on \(H\) is defined by
\[
(x\otimes y)z=\langle z,y\rangle x,
\qquad \text{for all}~ z\in H.
\]

The numerical range and numerical radius of \(A\) are defined,
respectively, by
\[
W(A)=\{\langle Ax,x\rangle:
x\in H,\ \|x\|=1\},
\]
and
\[
w(A)=\sup\{|\lambda|:\lambda\in W(A)\}.
\]

The $q$-numerical range and the $q$-numerical radius of
\(A\) are defined, respectively, by
\[
W_q(A)=  \{\langle Ax,y\rangle: \|x\|=1, \|y\|=1, \langle x,y\rangle =q ~\text{where}~ x, y \in H\},
\]
and
\[
w_q(A)=\sup\{|\lambda|:\lambda\in W_q(A)\}.
\] 
Recall that the trace of a rank-one operator $u\otimes v$ is given by $\operatorname{tr}(u\otimes v)=\langle u,v\rangle$.
 Let \(\{e_\alpha\}_{\alpha\in\Lambda}\) be a fixed but arbitrary orthonormal
basis of \(H\). The conjugation \(J:H\to H\) associated with
this basis is defined by
\[
J\left(\sum_{\alpha\in\Lambda}x_\alpha e_\alpha\right)
=
\sum_{\alpha\in\Lambda}\overline{x_\alpha}\,e_\alpha.
\]
The transpose of \(A\in B(H)\), with respect to this fixed
orthonormal basis, is defined by $A^{\mathrm{t}}=JA^*J.$ Let $\sigma:\mathbb{C}\to\mathbb{C}$ be a field automorphism. For a matrix \(X=(x_{ij})\in M_{m,n}(\mathbb{C})\), we define
$$
X^\sigma=(\sigma(x_{ij}))\in M_{m,n}(\mathbb{C}),$$

that is, $X^\sigma$ is the matrix obtained by applying $\sigma$ to each entry of $X.$

\section{Main Theorems}
Lemma \ref{lemma 1} was previously established in \cite{aouichaoui2026maps}, we provide an independent proof for the sake of completeness. Through out the paper, we restrict our attention to the case \(0<q<1\), since the corresponding preserver problems for the ordinary numerical range (\(q=1\)) have already been extensively investigated in the literature and $\dim H \ge 2$ because in dimension one Hilbert space $H$ the $q$-numerical range is empty for every operator when \(0<q<1\).
\begin{lemma}\label{lemma 1}
Let $\dim H \ge 2.$ $W_q(A) = \{0\}$ if and only if $A=0.$
\end{lemma}
\begin{proof}
Suppose $W_q(A) = \{0\}.$ Let $x, z \in H$ be unit vectors satisfying $x \perp z.$ Put $y_{+} = qx + \sqrt{1-q^2}z$ and $y_{-} = qx - \sqrt{1-q^2}z.$ Then $\|y_+\| = \|y_{-}\|= 1$ and $\langle x, y_+\rangle = \langle x, y_{-}\rangle = q.$ Hence $\langle Ax, y_{+}\rangle = \langle Ax , y_{-}\rangle =0.$ Adding these equalities gives $2q\langle Ax, x\rangle = 0$ for all $x\in H.$ Therefore, $A=0.$

The converse is obvious.
\end{proof}

\begin{theorem}\label{thm 2}
Let  \(\dim H\geq 2\),
\(0<q<1\), and  $Q = u \otimes v,$ where $u, v \in H \setminus \{0\}.$  
Then \(W_q(Q)\) is a closed elliptical disk with foci \(0\) and
\(q\langle u,v\rangle\). More precisely,
$$
W_q(Q)=
\left\{
z\in\mathbb C:
|z|+|z-q\langle u,v\rangle|\leq L
\right\},
$$
where
$$
L=\|u\|\|v\|
+\sqrt{1-q^2}\,
\sqrt{\|u\|^2\|v\|^2-|\langle u,v\rangle|^2}.$$
\end{theorem}

\begin{proof}

Put
$\tau=\langle u,v\rangle,\quad
p=\sqrt{\|u\|^2\|v\|^2-|\tau|^2}.$
By the Cauchy--Schwarz inequality, \(p\geq0\). Suppose first that \(u\neq0\). Choose $e_1=\frac{u}{\|u\|}.$
If \(p>0\), choose a unit vector \(e_2\perp e_1\) such that
$v=\frac{\overline{\tau}}{\|u\|}e_1
+\frac{p}{\|u\|}e_2.$
Consequently,
\[
Qe_1=\tau e_1,\qquad Qe_2=pe_1.
\]
Moreover, \(Q\) vanishes on
\(\operatorname{span}\{e_1,e_2\}^{\perp}\). Thus, relative to the
decomposition
\[
H=\operatorname{span}\{e_1,e_2\}
\oplus\operatorname{span}\{e_1,e_2\}^{\perp},
\]
we have
$$
Q=A_0\oplus0,\qquad
A_0=
\begin{pmatrix}
\tau&p\\
0&0
\end{pmatrix}.$$
The same representation holds when \(p=0\), by choosing any unit
vector \(e_2\perp e_1\).

Notice also that $Q^2=\tau Q.$
Hence \(Q\) is a quadratic operator. By Corollary 3.3 \cite{li2011elliptical}, the \(q\)-numerical
range of this quadratic operator agrees with that of its canonical
\(2\times2\) matrix, or with its interior. In the present case, the
positive operator in the canonical representation is \(pI\) on a
one-dimensional space, so its norm is attained. Therefore,
$$W_q(Q)=W_q(A_0).$$
In particular, the resulting elliptical disk is closed. Proposition $1.6 (a)$ \cite{li1998some} confirms that the eccentricity is $q$ and foci are $0,$ and $q\tau.$ Using Theorem 2.1 \cite{denvcic2025q}, we obtain $L = \|u\|\|v\|
+\sqrt{1-q^2} \sqrt{\|u\|^2\|v\|^2-|\langle u,v\rangle|^2}.$
\end{proof}

\begin{lemma}\label{lemma 3}
Let $\dim H \ge 2$ and $P \in \mathscr{B}(H)$ be a rank one orthogonal projection  and $Q$ be a rank one idempotent operator in $\mathscr{B}(H).$ Suppose $a \ne 0$ and $W_{q}(aQ) = W_q(P).$ Then $a =1$ and $Q$ is a rank one orthogonal projection.
\end{lemma}
\begin{proof}
Write $Q = u \otimes v$ with $\|u\|=1$ and $\langle u, v \rangle =1.$ Put 
\begin{align}\label{equ 1}
r = \|Q\| = \|v\| \ge 1. 
\end{align}
Using Theorem \ref{thm 2}, we get $$W_q(Q) = \{z \in \mathbb{C}: |z| + |z-q| \le r + \sqrt{1-q^2}\sqrt{r^2-1}\}.$$
From equation (\ref{equ 1}), we have $v = u + u_0,$ where $u_0 \in \operatorname{span}\{u\}^{\perp}.$ Moreover,
$\|u_0\|= \sqrt{r^2 -1}.$  By Theorem \ref{thm 2}, we get
$$W_q(P) = \{z \in \mathbb{C}: |z| + |z-q| \le 1.\}$$ Since $W_q(aQ) = W_q(P).$ Comparing the foci of both $q$-numerical range, we conclude that $aq = q,$ hence $a =1.$ Again, comparing the major axes, we obtain $r + \sqrt{1-q^2} \sqrt{r^2 -1} = 1.$ Consequently, $r=1$ because $\sqrt{1-q^2} \sqrt{r^2 -1} = 1 -r\ge 0$ and $r\ge 1.$ Thus $\|Q\| = \|v\| =1 =\|u\| = |\langle u, v\rangle|.$ Therefore, $Q= u \otimes u$ is a rank one orthogonal projection. 
\end{proof}
\begin{theorem}\label{thm 4}
Let $\dim H \ge 2$ and $\Phi$ be a surjective map on $\mathscr{B}(H).$ Then 
\begin{align}\label{equ 2}
W_q(\Phi(A)\Phi(B)\Phi(A)) = W_q(ABA)
\end{align}for all $A, B \in \mathscr{B}(H)$ if and only if there exists a unitary operator $U \in \mathscr{B}(H)$ and a complex scalar $\lambda$ with $\lambda^3 =1$ such that one of the following holds:
\begin{align*}
    \textit{(i)} \quad \Phi(A) = \lambda UAU^* \text{ for all }A\in \mathscr{B}(H),\\
    \textit{(ii)} \quad \Phi(A) = \lambda UA^tU^* \text{ for all }A\in \mathscr{B}(H).
\end{align*}
\end{theorem}
\begin{proof}
We divide the proof into three cases. \\
$\textit{Case I:}$ Assume that $\dim H=2.$ Using equation (\ref{equ 9}) and Proposition 1.6(a) \cite{li1998some}, we obtain that the eigenvalues of $\Phi(A)\Phi(B) \Phi(A)$ are same with the eigenvalues of $ABA$ for all $A, B \in \mathscr{B}(H).$  By Theorem 2.1 \cite{chan2007mappings}, the map $\Phi$ has one of the following forms:
\begin{align*}
\text{(i)}\quad \Phi(A) =  \lambda T^{-1}AT \text{ for all } A\in \mathscr{B}(H)\\
\text{(i)}\quad \Phi(A) =  \lambda T^{-1}A^tT \text{ for all } A\in \mathscr{B}(H),
\end{align*} for some invertible operator $T \in \mathscr{B}(H)$ and $\lambda^3=1.$ Since any rank one orthogonal projection $P= P^3.$ So, either $W_q(T^{-1}PT) =W_q(P)$ for all rank one orthogonal projections $P$ or $W_q(T^{-1}JPJT) =W_q(P)$ for all rank one orthogonal projections $P.$ It follows from Lemma \ref{lemma 3} that $TT^* P = PTT^*$ for all rank one orthogonal projections $P$ or $(JTT^*J)P= P(JTT^*J)$ for all rank one orthogonal projections $P.$  Hence $TT^* = cI$ for some $c>0.$ By polar decomposition of $T^*,$ we get $T^* = \sqrt{c}U$ for some unitary operator $U \in \mathscr{B}(H).$  Consequently, $T= \sqrt{c}U^*.$ Therefore, the map $\Phi$ has one of the following forms:
\begin{align*}
\text{(i)}\quad \Phi(A) =  \lambda UAU^* \text{ for all } A\in \mathscr{B}(H)\\
\text{(i)}\quad \Phi(A) =  \lambda UA^tU^* \text{ for all } A\in \mathscr{B}(H),
\end{align*} for some unitary operator $U \in \mathscr{B}(H)$ and $\lambda^3=1.$ \\
$\textit{Case II:}$ Assume that $2 <\dim H  = n < \infty.$
Lemma \ref{lemma 1} says that $$\Phi(A)\Phi(B)\Phi(A) =0 \quad \text{if and only if} \quad  ABA=0,$$ for all $A, B \in M_n(\mathbb{C}).$ Applying Theorem 2.1, we obtain an invertible matrix $T \in M_n(\mathbb{C}),$ a field automorphism $\sigma: \mathbb{C} \to \mathbb{C},$ and a scalar function $\alpha: M_n(\mathbb{C})  \to \mathbb{C}\setminus \{0\}$ such that one of the following holds:
\begin{align}\label{equ 3}
\Phi(A) = \alpha(A)TA^\sigma T^{-1} \text{ for all } A \in M_n(\mathbb{C}),
\end{align}
or 
\begin{align}\label{equ 4}
\Phi(A) = \alpha(A) T(A^\sigma)^t T^{-1} \text{for all } A \in M_n(\mathbb{C}).
\end{align}
We show that $\sigma(z) =z$ for all $z \in \mathbb{C}.$ Suppose that $\sigma(z_0) \ne z_0$ for some $z_0 \in \mathbb{C}.$ Take $X =\operatorname{diag}(1,z_0,0,\ldots,0) \in M_n(\mathbb{C}),$ $P_1 = e_1 \otimes e_1$ and $P_2 = e_2 \otimes e_2,$ where $e_1 = (1, 0, \dots, 0)^T \in \mathbb{C}^n$ and  $e_2 = (0, 1, \dots, 0)^T \in \mathbb{C}^n.$ We have $P_1XP_1 =P_1$ and $P_2XP_2 = z_0 P_2.$ Now consider equation (\ref{equ 3}), we get $$W_q(\alpha(P_1)^2 \alpha(X) P_1X^{\sigma}P_1) = W_q(P_1).$$ Comparing the non zero foci from both $q$-numerical ranges, we get $\alpha(P_1)^2 \alpha(X) = 1.$ Again, considering equation (\ref{equ 3}) and comparing the non-zero foci of $$W_q(\alpha(P_2)^2 \alpha(X) P_2 X^\sigma P_2) = W_q(z_0P_2),$$ we get $\sigma(z_0) = z_0$ which is a contradiction. Similarly take matrix $X = \operatorname{diag}(1, z_0,0,\ldots,0) \in M_n(\mathbb{C})$ and consider equation (\ref{equ 4}), we obtain $\sigma(z_0) = z_0$ which is again a contradiction. So, $\sigma(z) =z$ for all $z \in \mathbb{C}.$ Consequently, we have two possible following  forms:
\begin{align}\label{equ 5}
\Phi(A) = \alpha(A) TAT^{-1} \text{ for all } A\in M_n(\mathbb{C}),
\end{align}
or
\begin{align}\label{equ 6}
\Phi(A) = \alpha(A) TA^tT^{-1} \text{ for all } A\in M_n(\mathbb{C}).
\end{align}
Let $P$ be any rank one orthogonal projection. First put $A=B=P$ in equation (\ref{equ 2}), we obtain $W_q(\Phi(P)^3) = W_q(P).$ Using either representation (\ref{equ 5}) or (\ref{equ 6}), we get $W_q(\alpha(P)^3 P) = W_q(P)$ or $W_q(\alpha(P)^3 JPJ) = W_q(P)$ respectively. Comparing the non-zero foci, we have $\alpha(P)^3 = 1.$ Now put $A=P$ and $B=I$ in equation (\ref{equ 2}) and using the representation (\ref{equ 5}) or (\ref{equ 6}), then comparing the non-zero foci of $q$-numerical ranges, we get $\alpha(P)^2 \alpha(I) = 1.$ So $\alpha(P) = \alpha(I)$ for all rank one orthogonal projection $P.$ Put $\alpha(P) = \lambda,$ hence $\lambda^3 =1.$ \\
Taking $A=B=P$ in equation (\ref{equ 2}), the relation $\lambda^3 =1$ and two equations (\ref{equ 5}) and (\ref{equ 6}) yield that $W_q(TPT^{-1}) = W_q(P)$ for all rank one orthogonal projections $P$ or $W_q(TJPJT^{-1}) = W_q(P)$ for all rank one orthogonal projections $P.$ By Using Lemma (\ref{lemma 3}), we get $TPT^{-1}$ is selfadjoint for all rank one orthogonal projections $P$ or $TJPJT^{-1}$ is selfadjoint for all rank one orthogonal projections $P.$ Consequently $PT^*T = T^*TP$ for all rank one orthogonal projections $P$ or $PJ(T^*T)J = J(T^*T)J P$ for all rank one orthogonal projections $P.$ Since $\dim H >2,$ it follows that $T^*T = \mu I,$ for some $\mu >0.$ By polar decomposition of $T,$ we conclude that $T = \sqrt{\mu}U,$ where $U$ is unitary in $M_n(\mathbb{C}).$\\
Let $D \in M_n(\mathbb{C})$ be non-zero. Then $\langle Dx, x \rangle \ne 0$ for some $x \in \mathbb{C}^n.$ Let $P= x \otimes x.$ Write $b = \langle Dx, x \rangle \ne 0.$ We have $PDP = bP.$ Put $A=P$ and $B= D$ in (\ref{equ 2}), we get $W_q(\lambda^2 \alpha(D)PDP) = bW_q(P)$ or $W_q(\lambda^2 \alpha(D)JPD^*PJ) = bW_q(P).$ Comparing their non-zero foci of $q$-numerical ranges and using the identity $\lambda^3=1,$ we confirm that $\alpha(D) = \lambda.$ Therefore, using equations (\ref{equ 5}) and  (\ref{equ 6}), we conclude that one of the following  forms holds:
\begin{align*}
\Phi(A) = \lambda UAU^* \text{ for all } A\in M_n(\mathbb{C}),
\end{align*}
or
\begin{align*}
\Phi(A) = \lambda UA^tU^*\text{ for all } A\in M_n(\mathbb{C}),
\end{align*}
where $\lambda^3 =1$ and $U\in M_n(\mathbb{C})$ is unitary.\\\
$\textit{Case III:}$ Assume that $\dim H = \infty.$ Lemma \ref{lemma 1} yields that $$\Phi(A)\Phi(B)\Phi(A) =0 \quad \text{if and only if} \quad  ABA=0,$$ for all $A, B \in \mathscr{B}(H).$ Theorem 2.2 \cite{dobovivsek2007mappings} says that there is scalar function $h : \mathscr{B}(H) \to \mathbb{C}\setminus \{0\}$ such that one of the following holds:
\begin{enumerate}[label=(\roman*)]
    \item There is a bounded linear or conjugate linear bijective $T: H \to H$ such that $\Phi(A) = h(A)TAT^{-1}$ for all $A \in \mathscr{B}(H),$
    \item There is a bounded linear or conjugate linear bijective $T: H \to H$ such that $\Phi(A) = h(A)TA^*T^{-1}$ for all $A \in \mathscr{B}(H).$
\end{enumerate}
We can express the resulting possibilities in the unified form \begin{align}\label{equ 7}
\Phi(A) = h(A)T\Gamma(A)T^{-1} \quad \text{for all } \quad A\in \mathscr{B}(H)
\end{align} where $T \in \mathscr{B}(H)$ is a bounded invertible operator and $\Gamma(A) \in \{A, JAJ, A^*, A^t\}.$
Let $P$ be any rank one orthogonal projection. Since $\Gamma(I) =I,$ we have $\Phi(I) = h(I)I.$ Putting $A=I$ and $B=P$ in equation (\ref{equ 2}), we get $$W_q(\Phi(I)\Phi(P)\Phi(I)) = W_q(P).$$ By equation (\ref{equ 7}), it follows that $W_q(h(I)^2h(P)T\Gamma(P)T^{-1}) = W_q(P).$ Observe that $\Gamma(P)$ is a rank one orthogonal projection for each of the four possibilities. Thus $Q = T \Gamma(P)T^{-1}$  rank one idempotent. Applying Lemma (\ref{lemma 3}), we conclude that $T\Gamma(P)T^{-1}$ is rank one orthogonal projection and $h(I)^2 h(P) = 1.$ So, the condition $T\Gamma(P)T^{-1}= (T\Gamma(P)T^{-1})^*$  for all rank one orthogonal projections $P$ confirms that two possibilities either $P(T^*T) = (T^*T)P$  for all rank one orthogonal projections $P$ or $P(JT^*TJ) = (JT^*TJ)P$  for all rank one orthogonal projections $P.$ Thus $T^*T = \lambda I$ for some $\lambda >0.$ By using the polar decomposition of linear  $T,$ we obtain $T = \sqrt{\lambda}U,$ where $U \in \mathscr{B}(H)$ is unitary. Hence 
\begin{align}\label{equ 8}
\Phi(A) = h(A)U\Gamma(A)U^* \quad \text{for all } A\in \mathscr{B}(H). 
\end{align}
Suppose that either $\Gamma(A) = JAJ$ for all $A \in \mathscr{B}(H)$ or $\Gamma(A) = A^*$ for all $A \in \mathscr{B}(H).$ Choose an operator $D = \operatorname{diag}(1, i, 0, \ldots, 0, \ldots),$ $P_1 = e_1 \otimes e_1$ and $P_2 = e_2 \otimes e_2.$ Then $P_1DP_1 =P_1$ and $P_2DP_2 = iP_2.$ Taking $A=P_1 , B=D$ and $A=P_2 , B=D$ in equation (\ref{equ 2}) and using equation (\ref{equ 8}), we obtain  \begin{align*}W_q(h(P_1)^2h(D)\Gamma(P_1)\Gamma(D)\Gamma(P_1)) = W_q(P_1) \\ \text{ and }W_q(h(P_2)^2h(D)\Gamma(P_2)\Gamma(D)\Gamma(P_2)) = W_q(iP_2).\end{align*}
Moreover, Taking $A=P_1, B = I$ and $A=P_2, B=I$ in equation (\ref{equ 2}), we get \begin{align*}W_q(h(P_1)^2h(I)\Gamma(P_1)\Gamma(I)\Gamma(P_1)) = W_q(P_1)\\ \text{and}  \quad W_q(h(P_2)^2h(I)\Gamma(P_2)\Gamma(I)\Gamma(P_2)) = W_q(P_2).\end{align*}
When $\Gamma(A) = JAJ ,$ then $$W_q(h(P_1)^2h(D)JP_1J) = W_q(P_1) \quad \text{and} \quad W_q(-ih(P_2)^2 h(D)JP_2J) = W_q(iP_2);$$  $$W_q(h(P_1)^2h(I)JP_1J) = W_q(P_1) \text{ and }W_q(h(P_2)^2h(I)JP_2J) = W_q(P_2).$$ Comparing the nonzero foci of the $q$-numerical ranges, we get $h(P_1)^2h(D) =1 ,$  $h(P_2)^2h(D) = -1,$ $h(P_1)^2h(I) = 1$ and $h(P_2)^2h(I) =1.$ Thus $h(D) = h(I)$ and $h(D) = -h(I)$ which is a contradiction. Similarly we get a contradiction when $\Gamma(A) = A^*.$ Hence, the two possibilities $\Gamma(A) = JAJ$ and $\Gamma(A)= A^*$ are excluded. We show that the function $h$ is constant. Let a non zero operator $C \in \mathscr{B}(H).$ There exists a unit vector $x \in H$ such that $c = \langle Cx, x \rangle \ne 0$ for some $c \in \mathbb{C}.$ Let $P = x \otimes x.$ Then $PCP = cP.$ Taking $A= P, B=C$ in equation (\ref{equ 2}) and using equation (\ref{equ 8}) and the identities $\Gamma(A) = A $ and $\Gamma(A) = A^t ,$ then comparing non-zero foci of $q$-numerical ranges, we get $h(P)^2h(C) = 1.$ Now take $A= P, B=I$ in equation (\ref{equ 2}) and using equation (\ref{equ 8}) and the identities $\Gamma(A) = A $ and $\Gamma(A) = A^t ,$ then comparing non-zero foci of $q$-numerical ranges, we get $h(P)^2h(I) = 1.$ Consequently, $h(C) = h(I)= \mu$ for some $\mu \in \mathbb{C}$ and all non zero $C \in \mathscr{B}(H).$ Similarly, take $A=B=1$ in equation (\ref{equ 2}) and using equation (\ref{equ 8}) and the identities $\Gamma(A) = A $ and $\Gamma(A) = A^t ,$ then comparing non-zero foci of $q$-numerical ranges, we get $\mu^3 =1.$ Therefore, one of the following holds:
\begin{enumerate}[label=(\roman*)]
\item $\Phi(A) = \mu UAU^* \text{ for all } A \in \mathscr{B}(H),$
\item $\Phi(A) = \mu UA^tU^* \text{ for all } A \in \mathscr{B}(H),$
\end{enumerate}
where $\mu^3 =1$ and $U \in \mathscr{B}(H)$ is unitary.
The converse is obvious.
\end{proof}
\begin{theorem}\label{thm 5}
Let $\dim H \ge 2$ and $\Phi$ be a surjective map on $\mathscr{B}(H).$ Then 
\begin{align}\label{equ 9}
W_q(\Phi(A)\Phi(B)) = W_q(AB)
\end{align}
for all $A, B \in \mathscr{B}(H)$ if and only if there exists a unitary operator $U \in \mathscr{B}(H)$ such that one of the following holds:
\begin{align*}
    \textit{(i)} \quad \Phi(A) = UAU^* \text{ for all }A\in \mathscr{B}(H),\\
    \textit{(ii)} \quad \Phi(A) = - UAU^* \text{ for all }A\in \mathscr{B}(H).
\end{align*}
\end{theorem}
\begin{proof}
We divide the proof into three cases.\\
$\textit{Case I:}$ Assume that $\dim H=2.$ Using equation (\ref{equ 9}) and Proposition 1.6(a) \cite{li1998some}, we obtain that the eigenvalues of $\Phi(A)\Phi(B)$ are same with the eigenvalues of $AB$ for all $A, B \in \mathscr{B}(H).$ Consequently, $\operatorname{tr}(\Phi(A)\Phi(B)) = \operatorname{tr}(AB)$ for all $A, B \in \mathscr{B}(H).$ It follows from Proposition 1.1 \cite{chan2007mappings} that $\Phi$ is linear. Consequently, the desired characterization of $\Phi$ follows directly from Corollary 2.4 of \cite{aouichaoui2026maps}.

$\textit{Case II:}$  Assume that $2 < \dim H = n < \infty.$ Lemma (\ref{lemma 1}) yields that $\Phi(A)\Phi(B) = 0$ if and only if $AB=0$ for all $A,B \in M_n(\mathbb{C}).$ Lemma 2.3 \cite{cui2008maps} states that there exist a function $h: M_n(\mathbb{C}) \to \mathbb{C}\setminus \{0\},$ a invertible matrix $T \in M_n(\mathbb{C})$ and field automorphism $\sigma$ of $\mathbb{C}$ such that 
\begin{align}\label{equ 12}
\Phi(A) = h(A)TA^{\sigma}T^{-1} \text{ for all } A\in M_n(\mathbb{C}).
\end{align}
Putting $A = I$ in equation (\ref{equ 12}), $\Phi(I) = h(I)I.$ Write $c = h(I).$ Taking $A =B =I$ in equation (\ref{equ 9}), we obtain $W_q(c^2I) = W_q(I) = \{q\}.$ So $c = \pm 1.$ Now we show that $\sigma(z) = z$  for all $z \in \mathbb{C}.$ Suppose that there exists a $z_0 \in \mathbb{C}$ such that $\sigma(z_0) \ne z_0.$ Consider a diagonal matrix $X = \operatorname{diag}(1, z_0, 0, \ldots,0) \in M_n(\mathbb{C}),$ $P_1 =  \operatorname{diag}(1, 0, 0, \ldots,0)$ and  $P_1 =  \operatorname{diag}(0, 1, 0, \ldots,0).$ We get $P_1X=P_1$ and $P_2X = z_0 P_2.$  By an argument analogous to that used in the finite-dimensional case of Theorem \ref{thm 4}, we arrive at a contradiction. Hence $\sigma(z) =z$ for all $z \in \mathbb{C}.$ Consequently, we have \begin{align}\label{equ 13}
\Phi(A) = h(A)TAT^{-1} \text{ for all } A\in \mathscr{B}(H).
\end{align}
Let $P$ be any rank one orthogonal projection. Put $A=B=P$ in equation (\ref{equ 9}) and comparing the non-zero foci of their $q$-numerical ranges, we get $h(P)^2 =1.$ Again put $A=P, B=I$ in equation (\ref{equ 9}) and comparing the non-zero foci of their $q$-numerical ranges, we get $h(P) h(I) =1.$  Therefore, $h(P) =h(I) = \pm 1.$ Again $A=B =P$ in equation (\ref{equ 9}) confirms that $W_q(TPT^{-1}) = W_q(P).$ Since $TPT^{-1}$ is idempotent. Using Lemma (\ref{lemma 3}), we conclude that $(TPT^{-1})^* = TPT^{-1}$ which implies $(T^*T)P= P(T^*T)$ for all rank one orthogonal projection $P.$ Consequently, $T^*T = \mu I$ for some $\mu>0.$ By polar decomposition of $T,$ we get $T =\sqrt{\mu}U,$ where $U \in M_n(\mathbb{C})$ is unitary. So, $\Phi(A) =h(A)UAU^*$ for all $A \in M_n(\mathbb{C}).$ Take a nonzero $D \in M_n(\mathbb{C}).$ There exists $x \in \mathbb{C}^n$ such that $\langle Dx,x\rangle \ne 0.$ Putting $A= D$ and $B=x \otimes x$ in equation (\ref{equ 9}), and comparing the non-zero foci of their $q$-numerical range, we obtain $h(D) = \e$ for all $D \in M_n(\mathbb{C})\setminus\{0\},$ where $\e$ is either $1$ or $-1.$ Therefore, either $\Phi(A) = UAU^*$ for all $A\in M_n(\mathbb{C})$ or  $\Phi(A) = -UAU^*$ for all $A\in M_n(\mathbb{C}),$ where $U \in M_n(\mathbb{C})$ is unitary.

$\textit{Case III:}$ Assume that $\dim H = \infty.$ Lemma (\ref{lemma 1}) yields that $\Phi(A)\Phi(B) = 0$ if and only if $AB=0$ for all $A,B \in \mathscr{B}(H).$ Lemma 2.2 \cite{cui2008maps} states that there exist a function $h : \mathscr{B}(H) \to \mathbb{C}\setminus \{0\}$ and a bounded invertible linear or conjugate linear operator $T$ such that \begin{equation}\label{equ 10}
\Phi(A) = h(A)TAT^{-1}\end{equation} for all $A\in \mathscr{B}(H).$ Let $P$ be any rank one orthogonal projection. Then the equations (\ref{equ 9}) and (\ref{equ 10})  with $A=B=P$ gives $W_q(h(P)^2P) = W_q(\Phi(P)^2) = W_q(P).$ Comparing the non-zero foci of their $q$-numerical ranges, we get $h(P)^2 = 1$ for all rank one orthogonal projections $P.$ Let $x$ be a non-zero vector in $H$ and $P_x = x \otimes x.$  Using Lemma (\ref{lemma 3}) on  $W_q(TP_xT^{-1})= W_q(\Phi(P_x)^2) = W_q(P_x)$, we get $TP_xT^{-1}$ is selfadjoint. So, $T^*TP = PT^*T$ for all rank one orthogonal projection $P.$ Hence there exists a $\lambda >0$ such that $T^*T = \lambda I.$ By polar decomposition of linear or conjugate linear $T,$ we obtain $T = \sqrt{\lambda}U,$ where $U $ is unitary or conjugate unitary on $H$ respectively.\\
Suppose $T = \sqrt{\lambda}U$ where $U$ is conjugate unitary. Then $TAT^{-1} = UAU^*.$ Since $q$ is real, for conjugate unitary $U,$ we have $W_q(UXU^*) = \overline{W_q(X)}.$ Take rank one operators $A, B$ with $t =\operatorname{tr}(AB) \ne 0.$ Using equation (\ref{equ 9}) and comparing the non-zero foci of both $q$-numerical ranges of $W_q(h(A)h(B)UABU^*) = W_q(AB),$ we get $h(A)h(B) \overline{t} = t.$ Thus 
\begin{equation}\label{equ 11}
h(A) h(B) = \frac{t}{\overline{t}} \text{ when } \operatorname{tr}{AB} \ne 0.
\end{equation}
Now we show that equation (\ref{equ 11}) is impossible. Choose two orthonormal vectors $e_1, e_2 \in H$ and let $E_{ij} = e_i \otimes e_j,$ where $i,j=1,2.$ Let $A_1 = E_{11},$ $A_2 = E_{21}$ and $B_1 = E_{11} + E_{12},$ $B_2 = E_{11}+iE_{12}.$ All four operators have rank one. A direct calculation gives
\[
\begin{bmatrix}
\operatorname{tr}(A_1B_1) & \operatorname{tr}(A_1B_2)\\
\operatorname{tr}(A_2B_1) & \operatorname{tr}(A_2B_2)
\end{bmatrix}
=
\begin{bmatrix}
1 & 1\\
1 & i
\end{bmatrix}.
\] Applying equation (\ref{equ 11}), we get \[
\begin{bmatrix}
h(A_1) h(B_1) & h(A_1) h(B_2)\\
h(A_2) h(B_1) & h(A_2) h(B_2)
\end{bmatrix}
=
\begin{bmatrix}
1 & 1\\
1 & -1
\end{bmatrix},
\]  which is a contradiction because the determinants of the two sides are different. Thus $T = \sqrt{\lambda}U$ where $U \in \mathscr{B}(H)$ is unitary.  Again take rank one operators $A,B$ with $\operatorname{tr}(AB) \ne 0,$ using equation (\ref{equ 9}) and $\Phi(A) = h(A)UAU^*$ form, then comparing the non zero foci of $q$-numerical ranges, we get $h(A)h(B)=1.$ Now, write $A = x \otimes f$ and  $C = y \otimes g,$ where $x,y, f, g \in H \setminus \{0\}.$ Choose $z \in H$ such that $\langle z, f \rangle \ne 0 \ne \langle z,g\rangle.$ Similarly, choose $w \in H$ such that $\langle w, x \rangle \ne 0\ne \langle w, y \rangle.$ Set $B = z \otimes w.$ Then $\operatorname{tr}(AB) = \langle z, f \rangle \langle x, w \rangle \ne 0$ and $\operatorname{tr}(BC) = \langle z, g \rangle \langle y, w \rangle \ne 0.$ It follows that $h(A)h(B) = h(B)h(C) =1.$ Consequently, $h(A) =\mu$ for some non zero $\mu \in \mathbb{C}$ and for all rank one  $A \in \mathscr{B}(H)$ and $\mu^2 =1.$ Hence, either $\Phi(R) =  URU^*$ for all rank one operators $R$ or  $\Phi(R) =  -URU^*$ for all rank one operators $R.$ We now extend it for all $A \in \mathscr{B}(H) \setminus \{0\}.$ Fix an arbitrary $A \in \mathscr{B}(H)\setminus \{0\}.$ Let $R$ be any rank one operator. Then by equation (\ref{equ 10}), we have $$W_q(\e U^*\Phi(A)UR) = W_q(\Phi(A)\e URU^*) = W_q(AR),$$ where $\e =\pm 1.$ Put $\e U^*\Phi(A)U =X.$ Then $W_q(XR) = W_q(AR)$ for all rank one operators $R.$ Let $R =x \otimes f$ be an arbitrary rank one operator. Comparing the non zero foci of $q$-numerical ranges of $XR$ and $AR,$ we obtain $A= X.$ Therefore, $\Phi(A) = UAU^*$ for all $A \in \mathscr{B}(H)$ or $\Phi(A) =- UAU^*$ for all $A \in \mathscr{B}(H).$\\
The converse is obvious.
\end{proof}

\begin{theorem}\label{thm 6}
Let $\dim H \ge 2$ and $\Phi$ be a surjective map on $\mathscr{B}(H).$ Then 
\begin{align}\label{equ 14}
W_q(\phi(A)^* \Phi(B)) = W_q(A^*B)
\end{align}
for all $A, B \in \mathscr{B}(H)$ if and only if there exist unitary operators $U$ and $V$ on $\mathscr{B}(H)$ such that $\Phi(A) = UAV^*$ for all $A \in \mathscr{B}(H).$
\end{theorem}
\begin{proof}
We divide the proof into two cases.\\
\textit{Case I:} Assume that $\dim H =2.$ Using equation (\ref{equ 14}) and Proposition 1.6(a) \cite{li1998some}, we obtain that the eigenvalues of $\Phi(A)^*\Phi(B)$ are same with the eigenvalues of $A^*B$ for all $A, B \in \mathscr{B}(H).$ Now using Theorem 4 \cite{molnar2002some}, we get there exist unitary operators $U$ and $V$ on $\mathscr{B}(H)$ such that either $\Phi(A) = UAV$ for all $A\in \mathscr{B}(H)$ or $\Phi(A) = UA^tV$ for all $A\in \mathscr{B}(H).$ Suppose that $\Phi(A) = UA^tV$ for all $A\in \mathscr{B}(H).$ Then $$W_q(A^*B) = W_q(\Phi(A)^*\Phi(B)) = W_q(V^*(BA^*)^tV)= W_q(BA^*)$$ for all $A, B \in \mathscr{B}(H).$ This is not possible when $A= \begin{bmatrix} 1&0\\0&2\end{bmatrix}$ and $B= \begin{bmatrix} 0&1\\0&0\end{bmatrix}.$ Therefore $\Phi(A) = UAV$ for all $A \in \mathscr{B}(H)$ and $U$ and $V$ are unitaries in $\mathscr{B}(H).$\\
\textit{Case II:} Assume that $\dim H >2.$
Lemma \ref{lemma 3} yields that $\Phi(A)^* \Phi(B) =0$ if and only if $A^*B =0$ for all $A, B \in \mathscr{B}(H).$ Take $B=0.$ Since $\Phi$ is surjective. So $\Phi(0) =0.$ Suppose that $\Phi(A) = \Phi(C).$ Then equation (\ref{equ 14}) gives $W_q(A^*B) = W_q(C^*B)$ for all $B \in \mathscr{B}(H).$ Consider a rank one operator $B = x \otimes f.$ Comparing the non-zero foci of the $q$-numerical ranges of $W_q(A^* x \otimes f) = W_q(C^* x \otimes f),$ we get $\langle Af, x\rangle = \langle Cf, x \rangle$ for all $x, f \in H.$ So $A=C.$ Consequently, $\Phi$ is bijective.\\
Now put $A=B=I$ in equation (\ref{equ 14}). We have $W_q(\Phi(I)^* \Phi(I)) = \{q\}.$ Using Lemma 3.9 \cite{aouichaoui2026maps}, we get $\Phi(I)^* \Phi(I) = I$ which implies that $\Phi(I)$ is isometry. In fact $\Phi(I)$ is onto. If it was not onto, choose a non-zero $Y \in \mathscr{B}(H)$ with $Y^*\Phi(I) =0.$  By surjectivity, $Y =\Phi(A)$ for some $A \in \mathscr{B}(H).$ Taking $B=I$ in equation (\ref{equ 14}) gives $W_q(A^*) = W_q(Y^*\Phi(I)) = \{0\},$ hence $A =0.$ Then $Y = \Phi(0) =0$ which is a contradiction. Consequently, $\Phi(I)$ is unitary. Renaming $\Phi(I) = U_0 \in \mathscr{B}(H).$ Define \begin{align}\label{equ 15}\Psi(A) = U_0^* \Phi(A) \text{ for all } A \in \mathscr{B}(H).\end{align} This $\Psi$ is bijective, $\Psi(I) = I$ and 
\begin{align}\label{equ 16}
W_q(\Psi(A)^* \Psi(B)) = W_q(A^*B) \end{align} for all $A, B \in \mathscr{B}(H).$ In particular, when $A=I$ then $W_q(\Psi(B)) = W_q(B)$ for all $B \in \mathscr{B}(H).$\\
Now, we show that $\Psi$ preserves rank one. Let $A \in \mathscr{B}(H)$ be a rank one operator. For every non-zero $D \in \mathscr{B}(H)$, the surjectivity of $\Psi$ gives a $D_0 \in \mathscr{B}(H)$ such that $\Psi(D_0) =D.$ Using equation (\ref{equ 16}), $W_q(\Psi(A)^*D) = W_q(A^*D_0).$ Since $A^*$ has rank one. Then $W_q(\Psi(A)^*D)$ is an elliptical disk with $0$ as a focus for all non-zero $D \in \mathscr{B}(H)$ satisfying $\Psi(A)^*D \ne 0.$ Suppose that $\dim R(\Psi(A)^*) >1.$ We can choose orthonormal vectors $z_1, z_2 \in R(\Psi(A)^*)$ with $x_1, x_2 \in H$ such that $\Psi(A)^*x_1 =z_1$ and $\Psi(A)^*x_2 =z_2.$ Define $D = -\langle z, z_1\rangle x_1 +2 \langle z, z_2\rangle x_2$ for all $z \in H.$ So, $\Psi(A)^*D = -P_1 +2P_2$ where $P_1 =z_1 \otimes z_1$ and $P_2 =z_2 \otimes z_2.$ Thus $(\Psi(A)^*D)\vert_{\operatorname{span}\{z_1, z_2\}}$ has eigen values $-1, 2.$ Using Proposition 1.6(a) \cite{li1998some}, the foci of $W_q(\Psi(A)^*D)$ are $-q$ and $2q.$ Since one focus of $\Psi(A)^*D$ is $0.$ Hence $q=0$ is a contradiction. Therefore, $\dim R(\Psi(A)^*) = 1.$ It follows that $\dim R(\Psi(A)) = 1$ which implies that $\Psi $ preserves rank one.\\
Now we claim that $\Psi$ is linear.  Consider a rank one operator $T \in \mathscr{B}(H).$ Applying equation (\ref{equ 16}), $W_q(\Psi(T)^* \Psi(\alpha A+B)) = W_q(T^*(\alpha A+B)).$ Both products have rank atmost one. Comparing their non-zero foci gives 
\begin{align}\label{equ 17}
\operatorname{tr}(\Psi(T)^* \Psi(\alpha A+B)) = \operatorname{tr}(T^*(\alpha A+B))
\end{align}
for all $A, B \in \mathscr{B}(H)$ and $\alpha \in \mathbb{C}.$
Applying the same argument separately to $A$ and $B,$ we get \begin{align}\label{equ 18}
\operatorname{tr}(\Psi(T)^* \alpha\Psi( A)) = \operatorname{tr}(T^* (\alpha A)) \text{ and } \operatorname{tr}(\Psi(T)^* \Psi(B)) = \operatorname{tr}(T^*B),\end{align}
for all $A, B \in \mathscr{B}(H)$ and $\alpha \in \mathbb{C}.$ Subtracting the equations (\ref{equ 17}) and (\ref{equ 18}), we obtain $\operatorname{tr}(\Psi(T)^* (\Psi(\alpha A +B) - \alpha \Psi( A)-\Psi(B))=0.$ As $\Psi(T)$ runs through all rank one operators, hence $\Psi(\alpha A +B) = \alpha \Psi( A) + \Psi(B).$  Therefor $\Psi$ is linear. 

To prove weak operator continuity, take a net $(A_\alpha)$ converges in $\mathscr{B}(H)$ to $A \in \mathscr{B}(H)$ in the weak operator topology. Take arbitrary rank one operator $S$ such that $\Psi(S) = x \otimes y.$ Applying equation (\ref{equ 16}) and then comparing the non-zero foci of the $q$-numerical ranges $W_q((x \otimes y)^*\Psi(A_\alpha))$ with $W_q(S^*A_\alpha)$ and $W_q(S^*A)$ with $W_q(\Psi(S)^*\Psi(A))$ we get $$ \langle \Psi(A_\alpha)y, x\rangle = \operatorname{tr}( S^*A_\alpha) \to  \operatorname{tr}(S^*A) = \operatorname{tr}(\Psi(S))^*\Psi(A)) = \langle \Psi(A)y, x \rangle,$$ since $S^* A$ and $S^*A_\alpha$ rank one operators for all $\alpha.$ It shows that $\Psi(A_\alpha)$ weakly converges to $\Psi(A).$

Theorem 2 \cite{gyory1998linear} states that there exist an injective operator $U \in \mathscr{B}(H)$ and an operator $V \in \mathscr{B}(H)$ with dense range such that either $\Psi(A) = UAV$ for all $A\in \mathscr{B}(H)$ or $\Psi(A) = UA^tV$ for all $A\in \mathscr{B}(H).$ Moreover, $I = \Psi(I) = UV$ confirms that $U$ is bijective. So, $V$ is also bijective with $V=U^{-1}.$ Since $W_q(\Psi(A)) = W_q(A)$ for all $A \in \mathscr{B}(H).$ Then for all rank one orthogonal projections $P \in \mathscr{B}(H),$ either $W_q(UPU^{-1}) = W_q(\Psi(P)) = W_q(P)$ or $W_q(UJPJU^{-1}) = W_q(\Psi(P)) = W_q(P)$. Since, $UPU^{-1}$ and $UJPJU^{-1}$ are idempotent. By using Lemma \ref{lemma 3}, we get $(U^*U)P=P(U^*U)$ for all rank one orthogonal projections $P$ or $(U^*U)JPJ =JPJ(U^*U)$ for all rank one orthogonal projections $P$ because $UPU^{-1}$ and  $UJPJU^{-1}$ are selfadjoint for all rank one orthogonal projections $P.$ Thus there exists $\lambda>0$ such that $U^*U= \lambda I.$ By polar decomposition of $U = \sqrt{\lambda}U_1$ where $U_1 \in \mathscr{B}(H)$ is unitary. Now we conclude that one of the following holds:
\begin{align*}
\text{(i)} \Psi(A) = U_1AU_1^* \text{ for all } A \in \mathscr{B}(H),\\
\text{(ii)} \Psi(A) = U_1A^tU_1^* \text{ for all } A \in \mathscr{B}(H).
 \end{align*}
 Now, we exclude the transpose possibility. We know $W_q(X^t) = W_q(X)$ for all $X \in \mathscr{B}(H).$ So $$W_q(A^*B) = W_q(\Psi(A)^*\Psi(B)) = W_q((A^*)^tB^t) = W_q(BA^*).$$ Take two orthonormal vectors $e_1, e_2 \in H$ satisfying $Ae_1 =e_1, Ae_2 =2e_2$ and $Ax=0$ for all $x\in \operatorname{span}\{e_1,e_2\}^\perp$ and $Be_2 =e_1$ and $Bx=0$ for all $x\in \operatorname{span}\{e_2\}^\perp.$ Then $A^*B = B$ and $BA^* = 2B$ but $W_q(A^*B) \ne W_q(B^*A)$ is a contradiction. Consequently, $\Psi(A) = U_1AU_1^*$ for all $A \in \mathscr{B}(H).$ Since $\Phi(A) = U_0\Psi(A)$ for all $A \in \mathscr{B}(H).$ Therefore, $\Phi(A) = U_0U_1 AU_1^*$ for all $A \in \mathscr{B}(H)$ and $U_0U_1$ and $U_1$ both are unitary.\\
 The converse is obvious. 
 \end{proof}
 We define a new set  for an operator $C \in \mathscr{B}(H)$ as $$\mathscr{A}(C) = \big\{W_q(CXC): \text{ for all } X \in \mathscr{B}(H)\big\}.$$
 \begin{lemma}\label{lemma 7}
 Let $C\in\mathscr{B}(H)\setminus\{0\}$ satisfy
\begin{align}\label{equ 19}
\mathscr{A}(C)
=
\{\lambda W_q(P):\lambda\in\mathbb{C} \},
\end{align}
for a fixed rank-one orthogonal projection $P$.
Then there exist a nonzero scalar $\gamma\in\mathbb{C}$ and a
rank one orthogonal projection $Q$ such that
$$
C=\gamma Q.$$
\end{lemma}
\begin{proof}
Let $x,y\in H$ be arbitrary vectors such that $Cx\neq0 \text{ and }C^*y\neq0.$ Consider the rank-one operator $X=x\otimes y.$
Then $CXC= Cx\otimes C^*y \ne 0.$  By the definition of \(\mathscr A(C)\) and equation (\ref{equ 19}), there exists \(\lambda\in\mathbb C\setminus\{0\}\) such that
$W_q\big(Cx\otimes C^*y\big)
=\lambda W_q(P).$

Recall that, for a nonzero rank-one operator \(u\otimes v\), the foci of its \(q\)-numerical range are \(0\) and \(q\langle u,v\rangle\), and the length of its major axis is
\[
\|u\|\|v\|+
\sqrt{1-q^2}
\sqrt{\|u\|^2\|v\|^2-|\langle u,v\rangle|^2}.
\]

On the other hand, the foci of \(\lambda W_q(P)\) are \(0\) and \(\lambda q\), and its major-axis length is \(|\lambda|\). Comparing the foci and the major-axis lengths, we obtain
$\langle Cx,C^*y\rangle=\lambda$ and
$$
\begin{aligned}
&\|Cx\|\|C^*y\| +\sqrt{1-q^2}
\sqrt{\|Cx\|^2\|C^*y\|^2-
|\langle Cx,C^*y\rangle|^2}
=|\lambda|.
\end{aligned}$$
Since \(|\lambda|=|\langle Cx,C^*y\rangle|\), it follows that
$\|Cx\|\|C^*y\|
=
|\langle Cx,C^*y\rangle|.$

Thus, equality holds in the Cauchy–Schwarz inequality, and hence  $Cx$ and $C^*y$ are linearly dependent. Now, since \(C\neq0\), there exists \(y_0\in H\) such that
\(C^*y_0\neq0\) and for every \(x\in H\) with \(Cx\neq0\),
$Cx\in\operatorname{span}\{C^*y_0\}.$ Therefore,
$\dim R(C)=1.$\\
Similarly, choosing \(x_0\in H\) such that \(Cx_0\neq0\), we obtain $C^*y\in\operatorname{span}\{Cx_0\},$ where $y\in H,\ C^*y\neq0.$ Consequently, $R(C)=R(C^*).$
Since \(C\) has rank one and \(R(C)=R(C^*)\), there exist a unit vector \(e\in H\) and a nonzero scalar \(\gamma\in\mathbb C\) such that $C=\gamma(e\otimes e).$
Setting \(Q=e\otimes e\), we see that \(Q\) is a rank-one orthogonal projection. Hence ${C=\gamma Q.}$
\end{proof}
\begin{theorem}\label{thm 8}
Let $\dim H \ge2$ and $\Phi$ is a surjective map on $\mathscr{B}(H).$ Then
\begin{align}\label{equ 20}
W_q(\Phi(B)\Phi(A)^*\Phi(B)) = W_q(BA^*B)
\end{align}
for all $A, B \in \mathscr{B}(H)$ if and only if there exists a unitary operator $U$ such that one of the following holds:
\begin{align*}
&\textit{(i)} \quad \Phi(A) = UAU^* \text{ for all } A \in \mathscr{B}(H),\\
&\textit{(ii)} \quad \Phi(A) = UA^tU^* \text{ for all } A \in \mathscr{B}(H).
\end{align*}
\end{theorem}
\begin{proof}
The proof is divided two parts. \\
\textit{Case I:} Assume that $\dim H=2.$ Using equation (\ref{equ 20}) and Proposition 1.6(a) \cite{li1998some}, we obtain that the eigenvalues of $\Phi(B)\Phi(A)^*\Phi(B)$ are same with the eigenvalues of $BA^*B$ for all $A, B \in \mathscr{B}(H).$  By using Theorem 3.1\cite{zhang2011maps}, we get the required form of $\Phi.$

\textit{Case II:} Assume that $\dim H >2.$ We show that $\Phi(I) =I.$ Set $C =\Phi(I).$ Putting $A=B=I$ in equation (\ref{equ 20}), we get $W_q(CC^*C) =\{q\}.$ Using Lemma 3.9 \cite{aouichaoui2026maps}, we obtain $CC^*C = I.$ Consider $S = C^*C.$ Then $CS=I$ and $SC^*=I.$ Consequently, $S$ is bijective and positive. So $C=S^{-1}$ is also positive. Hence $S= C^2.$ It follows that $C^3=I.$ Since $C$ is positive, using spectral theorem of selfadjoint operator, we conclude that $\Phi(I) = I.$\\
Now putting $B =I$ in equation (\ref{equ 20}) gives \begin{align}\label{equ 21}
W_q(A^*) = W_q(\Phi(A)^*)
\end{align}
for all $A \in \mathscr{B}(H).$ For $B \in \mathscr{B}(H),$ define $\mathscr{A}(B) = \big\{ W_q(BXB): \text{ for all }X \in \mathscr{B}(H)\big\}.$ Since $\Phi$ is surjective. Then equation (\ref{equ 20}) implies $\mathscr{A}(B) = \mathscr{A}(\Phi(B)).$ Let $P$ be a rank one orthogonal projection. We know that $PXP = \lambda P$ for some scalar $\lambda \in \mathbb{C}$ and every scalar is attainable. So we have $\mathscr{A}(P) = \big\{\lambda W_q(P): \lambda \in \mathbb{C}\big\}.$ Now apply Lemma \ref{lemma 7}  to $$\mathscr{A}(\Phi(P)) = \mathscr{A}(P) = \big\{\lambda W_q(P): \lambda \in \mathbb{C}\big\},$$ we get a non-zero $\gamma \in \mathbb{C}$ and a rank one orthogonal projection $Q$ such that $\Phi(P) = \gamma Q.$ But $W_q(P) = W_q(\Phi(P)^*) = \overline{\gamma} W_q(Q) =  \overline{\gamma} W_q(P).$ So $\gamma =1,$ hence $\Phi(P) = Q$ is rank one orthogonal projection. Indeed, given a rank one orthogonal projection $R.$ Choose $S$ with $\Phi(S) = R.$ Then $ \mathscr{A}(S) = \mathscr{A}(R) = \big\{\lambda W_q(R): \lambda \in \mathbb{C})\big\}.$ Again applying Lemma \ref{lemma 7}, we get $S= \beta P_1$ for some non-zero $\beta \in \mathbb{C}$ and a rank one orthogonal projection $P_1 \in \mathscr{B}(H).$ Moreover, equation (\ref{equ 21}) says that $$W_q(R) = W_q(R^*) = W_q(\Phi(S)^*) = W_q(S^*)= \overline{\beta}W_q(P_1).$$ Thus $\beta =1.$ It means that $\Phi$ maps the rank one orthogonal projections bijectively onto themselves.\\
Let $P_x = x \otimes x$ for some non-zero unit vector $x \in \mathbb{C}.$ There exists a non-zero unit vector $u_x \in H$ such that $u_x \otimes u_x = P_{u_x} = \Phi(P_x).$ Take unit vectors $x, y$ and setting $B=P_x$ and $A=P_y$ in equation (\ref{equ 20}), we obtain $W_q(P_xP_yP_x) = W_q(P_{u_x}P_{u_y}P_{u_x}).$ Since $P_xP_yP_x = |\langle x,y\rangle|^2P_x$ and $P_{u_x}P_{u_y}P_{u_x} = |\langle u_x,u_y\rangle|^2 P_{u_x}.$ Consequently, $|\langle x, y\rangle| = |\langle u_x, u_y\rangle|$ because all $q$-numerical ranges of rank one orthogonal projections are same. By Wigner's Theorem \cite{molnar2000wigner}, there exists either a unitary operator or a conjugate unitary operator $V$ such that $\Phi(P_x) = UP_xU^*$ for all rank one orthogonal projections $P_x \in \mathscr{B}(H)$ or $\Phi(P_x) = VP_xV^*$ for all rank one orthogonal projections $P_x \in \mathscr{B}(H).$\\
Fix $A \in \mathscr{B}(H)$ and unit vector $x \in H.$ Put $B =P_x$ in equation (\ref{equ 20}) and $\Phi(P_x) = UP_xU^*$, we obtain 
\begin{align*}
\langle A^* x, x \rangle W_q(P_x) = W_q(P_xA^*P_x) &= W_q(\Phi(P_x)\Phi(A)^*\Phi(P_x))\\ &= \langle U^*\Phi(A)^*Ux, x \rangle W_q(P_x).
\end{align*}
Hence $\Phi(A) = UAU^*$ for all $A \in \mathscr{B}(H),$ where $U \in  \mathscr{B}(H)$ is unitary.\\
Similarly, Fix $A \in \mathscr{B}(H)$ and unit vector $x \in H.$ Put $B =P_x$ in equation (\ref{equ 20}) and $\Phi(P_x) = VP_xV^*$, we get 
\begin{align*}
\langle A^* x, x \rangle W_q(P_x) = W_q(P_xA^*P_x) &= W_q(\Phi(P_x)\Phi(A)^*\Phi(P_x))\\ &= \overline{\langle V^*\Phi(A)^*Vx, x \rangle} W_q(P_x)\\
&= \langle V^*\Phi(A)Vx, x\rangle W_q(P_x).
\end{align*}
Therefore, $\Phi(A) = VA^*V^* = VJA^t JV^*= U_1A^tU_1^*$ where $U_1 = VJ \in \mathscr{B}(H)$ is unitary and for all $A \in \mathscr{B}(H).$\\
The converse is obvious. 

\end{proof}

\section*{Funding}
The author gratefully acknowledges support from GA~\v{C}R(Grant No.~25-15444K) and RVO:67985840. 

\section*{Data Availability}
Data sharing is not applicable to this article as no data sets were generated or analyzed during the current study.

\section*{Declarations}
  The author confirms that there are no conflicts of interest regarding the publication of this manuscript.

\end{document}